\ifdefined\synctex\synctex=-1\relax\fi
\documentclass[reqno,english]{amsart}
\usepackage{amsfonts,amsmath,amssymb,amsthm,color}
\IfFileExists{pdfsync.sty}{\usepackage{pdfsync}}{}
\usepackage[colorlinks=true]{hyperref}

\newtheorem{lemma}{Lemma}[section]
\newtheorem{theorem}{Theorem}[section]

\begin{document}

\title[Minima of the Riesz and Yukawa atomic energies]{On minima of the Riesz and Yukawa atomic energies}
\author{Senping Luo}
\author{Juncheng Wei}
\address[S.~Luo]{School of Mathematics and Statistics, Jiangxi Normal University, Nanchang 330022, China}
\address[J.~Wei]{Department of Mathematics, Chinese University of Hong Kong, Shatin, NT, Hong Kong}
\email[S.~Luo]{luosp1989@163.com}
\email[J.~Wei]{wei@math.cuhk.edu.hk}
\date{}

\begin{abstract}

Let $B_{R_V}\subset\mathbb{R}^d$, $d\ge2$, be the centered ball of
volume $V>0$. For the Riesz and Yukawa atomic energies $\mathcal E$,
we prove that there exists a critical volume $V_*$ such that
\[
 \operatorname*{arg\,min}_{|F|=V}\mathcal E(F)=
 \begin{cases}
 \{B_{R_V}\},&0<V\le V_*,\\
 \varnothing,&V>V_*.
 \end{cases}
\]
For $d-2<s<d$ and $\beta>0$, we consider the pair energy $\mathcal G_\beta$
with kernel $|x|^2+\beta|x|^{-s}$ and prove that there exists a critical
volume $V_*^{\mathrm{pair}}$ such that
\[
 \operatorname*{arg\,min}_{|F|=V}\mathcal G_\beta(F)=
 \begin{cases}
 \varnothing,&0<V<V_*^{\mathrm{pair}},\\
 \{a+B_{R_V}:a\in\mathbb{R}^d\},&V\ge V_*^{\mathrm{pair}}.
 \end{cases}
\]
For $d-2<s<d-1$, we determine the common threshold
$V_*^{\mathrm{pair}}\in(0,\infty)$ for attainment and ball optimality,
answering a question raised by Cristoferi, Mora and Scardia~\cite[Section~1]{CMS}.
For $d-1\le s<d$, we obtain $V_*^{\mathrm{pair}}=+\infty$.

\end{abstract}

\maketitle

\section{Introduction and main results}\label{sec:introduction}

For two-dimensional lattice energies under non-monotone potentials,
the hexagonal lattice is energetically optimal (see, e.g., our previous
works~\cite{LW2022,Luo2023}). However, we now focus on energy minimization no longer restricted to
lattices and extended to general dimensions.
Let $d\ge2$, $\alpha>0$ and $V>0$. We place a nucleus of charge $\alpha$
at the origin and distribute a cloud of charge density $-\mathbf{1}_F$ on a
measurable set $F\subset{\mathbb{R}}^d$, $|F|=V$. For a radial potential $K$,
we minimize
\begin{equation}\label{eq:model}
 \mathcal E(\mathbf{1}_F)=\frac12\iint_{F\times F}K(x-y)\,dx\,dy
                   -\alpha\int_F K(x)\,dx,
 \qquad E(V)=\inf_{|F|=V}\mathcal E(\mathbf{1}_F).
\end{equation}
In the first term we account for repulsion within the cloud and in the
second for attraction to the nucleus. Throughout we identify sets up to null sets.

We consider the power-law potentials $K(x)=|x|^{-s}$, $0<s<d$, of
M.~Riesz \cite{MRiesz}. In $d\ge3$ we recover the Newtonian kernel at $s=d-2$.
In his model of nuclear forces, Yukawa \cite{Yukawa} introduced exponential
screening of the Coulomb interaction. In dimension three we write the
screened potential as $G_\kappa(r)=e^{-\kappa r}/(4\pi r)$, with
screening length $1/\kappa$. For $d\ge2$ we take $K(x):=G_\kappa(x)$,
the potential of a unit point source,
\begin{equation}\label{eq:yukawa-kernel}
 G_\kappa(x)=\int_0^\infty
     \frac{e^{-|x|^2/(4t)-\kappa^2t}}{(4\pi t)^{d/2}}\,dt,
 \qquad (-\Delta+\kappa^2)G_\kappa=\delta_0,\qquad \kappa>0 ,
\end{equation}
where we write $\delta_0$ for the unit point mass at the origin and require
$G_\kappa(x)\to0$ as $|x|\to\infty$.

Write $B_r=\{x\in{\mathbb{R}}^d:|x|<r\}$, $\omega_d=|B_1|$ and
$R_V=(V/\omega_d)^{1/d}$. For $d=3$ and $K(x)=|x|^{-1}$, Lu and Otto
\cite[Proposition~3]{LO} proved
\[
 E(V)=E(\alpha)=\mathcal E(\mathbf{1}_{B_{R_\alpha}}),\qquad V\ge\alpha .
\]
In Theorem~\ref{th:binding}, we determine precisely when a minimizing set exists.

For $\nu\ge0$ and $t>0$, we use the modified Bessel function of the first kind
and set
\[
 I_\nu(t)=\sum_{j=0}^\infty
 \frac{(t/2)^{2j+\nu}}{j!\,\Gamma(j+\nu+1)},\qquad
 \Phi_d(t)=(2\pi)^{d/2}t^{d/2}I_{d/2}(t).
\]

Our first main result can be stated as follows:
\begin{samepage}
\begin{theorem}[Minima of the atom energies under Riesz and Yukawa potentials]\label{th:binding}
Let $d\ge2$ be an integer and $\alpha>0$. Then, there exists threshold $V_*$ such that
\[
 \operatorname*{arg\,min}_{|F|=V}\Big(\frac12\iint_{F\times F}K(x-y)\,dx\,dy
                   -\alpha\int_F K(x)\,dx\Big)=
 \begin{cases}\{B_{R_V}\},&0<V\le V_*,\\
              \varnothing,&V>V_*.
 \end{cases}
\]
For $K(x)=|x|^{-s}$, $0<s<d$, the critical volume is
\[
 V_*=\frac{\alpha\,\Gamma(d-s/2)}{\Gamma(1+d/2)}
 \begin{cases}
 \dfrac{\Gamma(1+(d-s)/2)}{\Gamma(d-s)},&d\ge3,\quad 0<s\le d-2,\\[5pt]
 \dfrac{\Gamma((d-s)/2)}{\Gamma(d-s-1)},&d-2<s<d-1,\\[5pt]
 0,&d-1\le s<d .
 \end{cases}
\]
For $K(x)=G_\kappa(x)$, $\kappa>0$, the critical volume is
\[
 V_*=\frac{\omega_d}{\kappa^d}
    \big[\Phi_d^{-1}(\alpha\kappa^d)\big]^d ,
\]
where we invert $\Phi_d$ on $(0,\infty)$. In dimensions three and four we obtain
\[
 \begin{aligned}
 d=3:\quad &\Phi_3(t)=4\pi(t\cosh t-\sinh t),\qquad
 V_*=\frac{4\pi}{3\kappa^3}
   \big[\Phi_3^{-1}(\alpha\kappa^3)\big]^3 ,\\
 d=4:\quad &\Phi_4(t)=4\pi^2t^2I_2(t),\qquad
 V_*=\frac{\pi^2}{2\kappa^4}
   \big[\Phi_4^{-1}(\alpha\kappa^4)\big]^4 .
 \end{aligned}
\]
Numerically, at $\alpha=\kappa=1$, we have $0.963350202571\ldots$
in $d=3$ and $0.964000149049\ldots$ in $d=4$.
\end{theorem}
\end{samepage}

For the Riesz kernel we deduce from Theorem~\ref{th:binding} that
\[
 V_*>\alpha\ \ (0<s<d-2),\qquad
 V_*=\alpha\ \ (s=d-2>0),\qquad
 V_*<\alpha\ \ (d-2<s<d).
\]
For the Yukawa kernel we have $0<V_*<\alpha$, since
$\Phi_d(t)>\omega_d t^d$ for $t>0$.

For two disjoint phases with a prescribed bounded open positive phase
$\Omega^+$, Bonacini, Kn\"upfer and R\"oger \cite[Theorems~2.2--2.3]{BKR}
proved unique attainment for $V\le |\Omega^+|$ and nonattainment for
$V>|\Omega^+|$. In the planar logarithmic model with one unit nucleus,
Lieb, Rougerie and Yngvason \cite[Theorem~3.2]{LRY} identified the
neutral disk $B_{1/\sqrt\pi}$. For planar conducting drops of fixed area,
Muratov, Novaga and Ruffini \cite{MNR} determined the critical charge
for disk optimality and proved nonattainment above it.

We next consider quadratic pair attraction with Riesz repulsion. For $\beta\ge0$ and $|F|=V$, write
\begin{equation}\label{eq:pairintro}
 \mathcal G_\beta(F)=\frac12\iint_{F\times F}
       \big(|x-y|^2+\beta|x-y|^{-s}\big)\,dx\,dy .
\end{equation}
For the kernel $r^q/q+r^{-s}/s$, $0<s<d$, Choksi, Fetecau and Topaloglu
\cite[Theorem~2.1]{CFT} proved existence among densities $0\le\rho\le1$
of prescribed mass for $q>0$. Lopes \cite[Theorem~1.1]{Lopes} proved
uniqueness up to translation and radial symmetry for $2\le q\le4$.
For $d=3$ and the kernel $r^q+r^{-1}$, $q>0$, Frank and Lieb
\cite[Theorems~1--2]{FLLiquid} proved, for every minimizing density,
\[
 |\{\rho=1\}|=0\quad\text{for sufficiently small }V,\qquad
 |\{\rho=1\}|=V\quad\text{for sufficiently large }V .
\]
For \eqref{eq:pairintro} with $\beta>0$ and $s=d-2>0$, Burchard, Choksi and
Topaloglu \cite[Theorem~1.1]{BCT} obtained the threshold
$(d-2)\omega_d\beta/2$ in our normalization. For $d-2<s<d-1$, they
proved nonattainment for small volumes and ball optimality for large volumes.
Cristoferi, Mora and Scardia \cite[Introduction]{CMS} asked whether
the two thresholds coincide. In Theorem~\ref{thm:flock}, we answer this
open question affirmatively for quadratic attraction and $d-2<s<d-1$.

\begin{theorem}[Sharp volume threshold for quadratic pair attraction energy]\label{thm:flock}
Let $d\ge2$ be an integer and $d-2<s<d$. 
Then, there exists threshold $V_*^{\mathrm{pair}}$ such that
\[
 \operatorname*{arg\,min}_{|F|=V}\Big(\frac12\iint_{F\times F}
       \big(|x-y|^2+\beta|x-y|^{-s}\big)\,dx\,dy\Big)=
 \begin{cases}
 \varnothing,&0<V<V_*^{\mathrm{pair}},\\
 \{x+B_{R_V}:x\in{\mathbb{R}}^d\},&V\ge V_*^{\mathrm{pair}} .
 \end{cases}
\]
Here, for $\beta>0$, the critical volume is 
\[
 V_*^{\mathrm{pair}}=
 \begin{cases}
 \displaystyle\omega_d\left(
 \frac{s\beta\,\Gamma(1+d/2)\Gamma(d-s-1)}
 {2\Gamma(d-s/2)\Gamma((d-s)/2)}\right)^{d/(s+2)},
       &d-2<s<d-1,\\[6pt]
 +\infty,&d-1\le s<d .
 \end{cases}
\]
For $\beta=0$, we obtain precisely the translates of $B_{R_V}$ for every $V>0$.
\end{theorem}

For $d-2<s<d-1$ and $\beta>0$, we obtain a relation between the largest
volume $V_*$ for which the Riesz atom admits a minimizing ball and
the smallest volume $V_*^{\mathrm{pair}}$ for which a ball minimizes \eqref{eq:pairintro},
\begin{equation}\label{eq:linked-thresholds}
 \frac{V_*}{\alpha}
 \left(\frac{V_*^{\mathrm{pair}}}{\omega_d}\right)^{(s+2)/d}=\frac{s\beta}{2}.
\end{equation}
For $\beta=1$ and $d-2<s<d-1$, Bonacini, Cristoferi and Topaloglu
\cite[(1.5), Theorem~1.1]{FlockBCT2} computed the same threshold for
stability under the second variation. We obtain global minimality also at $V=V_*^{\mathrm{pair}}$.
For $d-1\le s<d$, Frank and Lieb \cite[Remarks~2(3)--(4) and~11]{FlockFL}
ruled out balls and suggested that no characteristic function minimizes.
For quadratic attraction and $\beta>0$, we prove their assertion for every $V>0$.

\noindent\emph{Main ideas of the proof.}
For the atom we relax to $0\le\rho\le1$, $\int_{{\mathbb{R}}^d}\rho\le V$.
By strict convexity and approximation by sets of volume $V$, we find a
unique relaxed minimizer $\rho_V$. We recover a minimizing set precisely when
\[
 \int_{{\mathbb{R}}^d}\rho_V=V,\qquad \int_{{\mathbb{R}}^d}\rho_V(1-\rho_V)=0 .
\]
For $d-2<s<d$, we use reflection to prove that any minimizing set is a ball.
Let $R=R_V$, $e_1=(1,0,\ldots,0)$ and
$U_R(r)=\int_{B_R}|re_1-y|^{-s}\,dy$. With the origin at the nucleus in
\eqref{eq:model} and at the barycenter in \eqref{eq:pairintro}, we obtain
\[
 \begin{aligned}
 \mathbf{1}_{B_R}\text{ minimizes the atomic energy}
 &\ \Longleftrightarrow\
 \sup_{r>0,\ r\ne R}\frac{-r^{s+1}U_R'(r)}s\le\alpha,\\
 B_R\text{ minimizes }\mathcal G_\beta
 &\ \Longleftrightarrow\
 \beta\sup_{r>0,\ r\ne R}\frac{-U_R'(r)}r\le 2V\qquad(\beta>0).
 \end{aligned}
\]
We evaluate both suprema by taking $r\to R$ and obtain \eqref{eq:linked-thresholds}
when $d-2<s<d-1$. For $0<s\le d-2$, we use the monotonicity of $r^s U_R(r)$.
For the Yukawa atom, we compute the exterior field of $B_R$ as
$[\alpha-\kappa^{-d}\Phi_d(\kappa R)]G_\kappa$ and evaluate $V_*$ by \eqref{eq:yukawa-coefficients}.

\noindent\emph{Organization of the paper.}
In Section~\ref{sec:common}, we prove the relaxation formula and derive
the variational inequalities. In Section~\ref{sec:riesz}, we prove
Theorem~\ref{th:binding} for the Riesz and Yukawa atoms.
In Section~\ref{sec:flock}, we prove Theorem~\ref{thm:flock} for quadratic pair attraction.

\section{Relaxation and variational inequalities}\label{sec:common}

We characterize attainment in \eqref{eq:model} by relaxing to the class
\[
 \mathcal A_V=\{p\in L^1({\mathbb{R}}^d):0\le p\le1,\ \textstyle\int_{{\mathbb{R}}^d}p\le V\}.
\]
For real $f,p\in L^1({\mathbb{R}}^d)\cap L^\infty({\mathbb{R}}^d)$ write
\[
 D(f,p)=\int_{{\mathbb{R}}^d}f(K*p),\quad D(f)=D(f,f),\quad
 \mathcal E(p)=\tfrac12D(p)-\alpha\int_{{\mathbb{R}}^d}Kp,\quad \Psi_p=\alpha K-K*p .
\]

\begin{lemma}[Relaxation]\label{th:relax}
For $V>0$ we have $E(V)=\min_{p\in\mathcal A_V}\mathcal E(p)$ with a
unique minimizer $\rho_V$, radial about the origin. Moreover,
\begin{equation}\label{eq:attainment}
 E(V)\text{ is attained by a set}\quad\Longleftrightarrow\quad
 \int_{{\mathbb{R}}^d}\rho_V=V\quad\text{and}\quad \int_{{\mathbb{R}}^d}\rho_V(1-\rho_V)=0 .
\end{equation}
\end{lemma}

\begin{proof}
For either kernel, we split the convolution at distance $t$ to obtain
\begin{equation}\label{eq:split}
 \|K*|f|\|_\infty\le \|f\|_\infty\int_{B_t}K+K(t)\|f\|_1
 \qquad(t>0).
\end{equation}
Approximating $K\mathbf{1}_{B_t}$ in $L^1$ by smooth functions of compact support
and letting $t\to\infty$, we obtain $K*f\in C_0({\mathbb{R}}^d)$.
For $\widehat f(\xi)=\int_{{\mathbb{R}}^d}e^{-ix\cdot\xi}f(x)\,dx$, we have
\begin{equation}\label{eq:fourier}
 D(f)=\frac1{(2\pi)^d}\int_{{\mathbb{R}}^d}\widehat K(\xi)|\widehat f(\xi)|^2\,d\xi,
 \qquad \widehat K(\xi)=
 \begin{cases}
 \dfrac{2^{d-s}\pi^{d/2}\Gamma((d-s)/2)}{\Gamma(s/2)}
                  |\xi|^{s-d},&K(x)=|x|^{-s},\\[4pt]
 (|\xi|^2+\kappa^2)^{-1},&K(x)=G_\kappa(x) .
 \end{cases}
\end{equation}
Indeed, $D(|f|)<\infty$ by \eqref{eq:split}. We apply Fubini's theorem and
Plancherel's identity to \eqref{eq:yukawa-kernel} and to
$|x|^{-s}=\Gamma(s/2)^{-1}\int_0^\infty u^{s/2-1}e^{-u|x|^2}\,du$.
In particular, $D(f)>0$ for $f\ne0$.

From $0\le p\le1$ and $\int_{B_T}p\le V$ for every $T>0$, we obtain
weak-star compactness of $\mathcal A_V$ in $L^\infty$.
If $p_j\rightharpoonup^*p$ in $\mathcal A_V$, we test against $K\mathbf{1}_{B_T}$
and estimate the tail by $2VK(T)\to0$. Hence $\int_{{\mathbb{R}}^d}Kp_j\to\int_{{\mathbb{R}}^d}Kp$.
Since $K*p\in C_0({\mathbb{R}}^d)$ and $\|p_j\|_1\le V$, we also have
\[
 D(p_j,p)\longrightarrow D(p),\qquad
 D(p_j)\ge 2D(p_j,p)-D(p)\quad\Longrightarrow\quad
 D(p)\le\liminf_{j\to\infty}D(p_j).
\]
We obtain a minimizer, unique by strict convexity in \eqref{eq:fourier}
and radial by rotational invariance.

To recover $p\in\mathcal A_V$ by sets of volume $V$, take $L$ large and set
\[
 q_L=\frac{V-\int_{B_L}p}{|B_{2L}\setminus B_L|}\mathbf{1}_{B_{2L}\setminus B_L},
 \qquad p_L=p\mathbf{1}_{B_L}+q_L .
\]
We have $0\le p_L\le1$, $\int_{{\mathbb{R}}^d}p_L=V$ and, by \eqref{eq:split},
\[
 \|q_L\|_1\le V,\quad \|q_L\|_\infty\to0
 \quad\Longrightarrow\quad
 |\mathcal E(p_L)-\mathcal E(p\mathbf{1}_{B_L})|
 \le(V+\alpha)\|K*q_L\|_\infty\to0.
\]
By monotone convergence in both terms, $\mathcal E(p\mathbf{1}_{B_L})\to\mathcal E(p)$.
Partition $[-2L,2L]^d$ into cubes $C$ of side $4L/n$. In each cube take
a rectangular slice of volume $\int_Cp_L$. For the union $F_n$ and
$\varphi\in C([-2L,2L]^d)$ we have
\[
 |F_n|=V,\qquad
 \left|\int_{[-2L,2L]^d}\varphi(\mathbf{1}_{F_n}-p_L)\right|
 \le V\max_C\sup_{x,y\in C}|\varphi(x)-\varphi(y)|\longrightarrow0 .
\]
At fixed $L$ and $M>0$, we may therefore pass to the limit in both energy
terms with the continuous kernel $\min\{K,M\}$, using weak convergence of the
product measures for the pair term. Uniformly for $p\in\mathcal A_V$ we bound
the energy error by $(V/2+\alpha)\int_{{\mathbb{R}}^d}(K-M)_+\to0$ as $M\to\infty$.
We obtain $E(V)\le\lim_{L\to\infty}\mathcal E(p_L)=\mathcal E(p)$.
Since $\mathbf{1}_F\in\mathcal A_V$ for $|F|=V$, we deduce equality of the infima
and conclude \eqref{eq:attainment} by uniqueness.
\end{proof}

\begin{lemma}[Variational inequalities]\label{cor:variational-inequalities}
Write $\Psi_V=\Psi_{\rho_V}$. For some $\tau_V\ge0$ we have
\begin{equation}\label{eq:EL}
 \rho_V=1\ \text{a.e. on }\{\Psi_V>\tau_V\},\qquad
 \rho_V=0\ \text{a.e. on }\{\Psi_V<\tau_V\},\qquad
 \tau_V\left(V-\int_{{\mathbb{R}}^d}\rho_V\right)=0 .
\end{equation}
Conversely, if $p\in\mathcal A_V$ and $\tau\ge0$ satisfy \eqref{eq:EL}
with $(p,\Psi_p,\tau)$ in place of $(\rho_V,\Psi_V,\tau_V)$, then $p=\rho_V$.
\end{lemma}

\begin{proof}
Set $E(0)=0$. By nesting the admissible classes and taking convex
combinations of their minimizers, we obtain a nonincreasing convex function
$E$. Choose $-\tau_V\in\partial E(V)$. Since $E(\int_{{\mathbb{R}}^d}\rho_V)=E(V)$,
we have $\tau_V\ge0$ and $\tau_V(V-\int_{{\mathbb{R}}^d}\rho_V)=0$.
For integrable $0\le p\le1$ the subgradient inequality gives
\[
 \mathcal E(p)+\tau_V\int_{{\mathbb{R}}^d}p\ge E(V)+\tau_V\int_{{\mathbb{R}}^d}\rho_V .
\]
We differentiate at $t=0+$ along $(1-t)\rho_V+tp$ to obtain
\[
 \int_{{\mathbb{R}}^d}(\tau_V-\Psi_V)(p-\rho_V)\ge0 .
\]
On bounded subsets of $\{\Psi_V>\tau_V\}$ and $\{\Psi_V<\tau_V\}$ we take
$p=1$ and $p=0$, respectively, keeping $p=\rho_V$ elsewhere. We obtain \eqref{eq:EL}.

Conversely, for $\rho\in\mathcal A_V$ we have $(\Psi_p-\tau)(p-\rho)\ge0$ a.e.
Expanding at $p$ and using $\tau(V-\int_{{\mathbb{R}}^d}p)=0$, we obtain
\begin{equation}\label{eq:calibration}
 \mathcal E(\rho)-\mathcal E(p)
 =\tfrac12D(\rho-p)+\int_{{\mathbb{R}}^d}(\Psi_p-\tau)(p-\rho)
       +\tau\left(V-\int_{{\mathbb{R}}^d}\rho\right)\ge\tfrac12D(\rho-p).
\end{equation}
By \eqref{eq:fourier} we conclude $p=\rho_V$.
\end{proof}

\section{The atomic threshold}\label{sec:riesz}

In this section we prove Theorem~\ref{th:binding}. For the Riesz kernel
we test the ball by spherical averaging and, when $d-2<s<d$, exclude
all other sets by reflection. For the Yukawa kernel we determine the radius
of exact screening from the exterior potential.
\subsection{The Riesz kernel}\label{sec:ball}

For $e_1=(1,0,\ldots,0)$ and $r,t,R>0$, write
\[
 A(r,t)=\mathop{\mkern2mu\rlap{\raise.35ex\hbox{\scriptsize$-$}}\mkern-2mu\int}\nolimits_{\mathbb S^{d-1}}|re_1-t\theta|^{-s}\,d\theta,\qquad
 U_R(r)=\int_{B_R}|re_1-y|^{-s}\,dy,\qquad \Psi_R(r)=\alpha r^{-s}-U_R(r).
\]

\begin{lemma}[The range $0<s\le d-2$]\label{lem:long}
For $d\ge3$ and $0<s\le d-2$, we have
$\rho_V=\mathbf{1}_{B_R}$ with $|B_R|=\min\{V,V_*\}$.
\end{lemma}

\begin{proof}
For $0<v<1$, we apply the divergence theorem and differentiate to obtain
\begin{align*}
 |\partial B_v|\,\partial_v A(1,v)
 &=s(s+2-d)\int_{B_v}|e_1-y|^{-s-2}\,dy\le0,\\
 \partial_v\big(v^s A(1,v)\big)
 &=sv^{s-1}\mathop{\mkern2mu\rlap{\raise.35ex\hbox{\scriptsize$-$}}\mkern-2mu\int}\nolimits_{\mathbb S^{d-1}}
       \frac{1-v\theta_1}{|e_1-v\theta|^{s+2}}\,d\theta>0 .
\end{align*}
For $r<t$ and $r>t$, respectively, we have
\[
 r^sA(r,t)=(r/t)^sA(1,r/t),\qquad r^sA(r,t)=A(1,t/r).
\]
Since $s<d-1$, we may pass to $r=t$ from either side. Integrating against
$|\partial B_t|\,dt$ on $(0,R)$, we obtain, for $0<r<u$,
\[
 r^sU_R(r)\le u^sU_R(u),\qquad
 r^sU_R(r)=u^sU_R(u)\quad\Longleftrightarrow\quad s=d-2\ \text{and}\ R\le r .
\]
In polar coordinates about $Re_1$, we compute
\[
 \lim_{r\to\infty}r^sU_R(r)=|B_R|,\qquad
 R^sU_R(R)=\frac{2^{d-s}R^d}{d-s}
 \int_{\{\theta\in\mathbb S^{d-1}:\,\theta_1>0\}}\theta_1^{d-s}\,d\theta
 =\frac{\alpha|B_R|}{V_*}.
\]
Consequently $V_*>\alpha$ for $s<d-2$, and $V_*=\alpha$ for $s=d-2$.
Choose $|B_R|=\min\{V,V_*\}$. Then
\[
 \Psi_R(R)=\alpha R^{-s}(1-|B_R|/V_*)\ge0,\qquad \Psi_R(R)(V-|B_R|)=0.
\]
For $0<r<R<t$, we have $r^s\Psi_R(r)\ge R^s\Psi_R(R)\ge t^s\Psi_R(t)$
and hence $\Psi_R(r)\ge \Psi_R(R)\ge \Psi_R(t)$.
Applying \eqref{eq:calibration} with $p=\mathbf{1}_{B_R}$ and
$\tau=\Psi_R(R)$, we obtain $\rho_V=\mathbf{1}_{B_R}$.
\end{proof}

For $d-2<s<d$, we use the fractional Laplacian with Fourier multiplier
$|\xi|^{d-s}$. For $u\in C_c^\infty({\mathbb{R}}^d)$ we may write
\[
 (-\Delta)^{(d-s)/2}u(x)
 =c_{d,s}\,\mathrm{p.v.}\!\int_{{\mathbb{R}}^d}
 \frac{u(x)-u(y)}{|x-y|^{2d-s}}\,dy,\qquad c_{d,s}>0 .
\]
From \eqref{eq:fourier} we obtain, in distributions,
\[
 (-\Delta)^{(d-s)/2}\Psi_V=
 \frac{2^{d-s}\pi^{d/2}\Gamma((d-s)/2)}{\Gamma(s/2)}
 (\alpha\delta_0-\rho_V).
\]
Since $K*\rho_V\in C_0({\mathbb{R}}^d)$ by \eqref{eq:split}, we have
$\Psi_V(0+)=+\infty$ and $\Psi_V(\infty)=0$.

\begin{lemma}[Monotonicity of the field]\label{lem:order}
For $0<r<u$, we have $\Psi_V(r)\ge \Psi_V(u)$.
\end{lemma}

\begin{proof}
We use the reflection argument of Chen, Li and Li \cite{CLL}.
For $a>0$, set $H=\{x_1>a\}$,
$x^*=(2a-x_1,x_2,\ldots,x_d)$ and $w(x)=\Psi_V(x^*)-\Psi_V(x)$.
On $H\cap\{w<0\}$ we deduce from \eqref{eq:EL} that
\[
 \Psi_V(x^*)<\tau_V\ \Longrightarrow\ \rho_V(x^*)=0,\qquad
 \Psi_V(x^*)\ge\tau_V\ \Longrightarrow\ \Psi_V(x)>\tau_V\ \Longrightarrow\ \rho_V(x)=1
 \quad\text{a.e.}
\]
Thus $\rho_V(x)-\rho_V(x^*)\ge0$, and $(-\Delta)^{(d-s)/2}w\ge0$ there
since $2ae_1\notin H\cap\{w<0\}$.
Suppose $\inf_Hw<0$. Convolve $w$ with a smooth nonnegative radial mollifier
supported in $B_\varepsilon$. We have $w|_{\partial H}=0$,
$w(\infty)=0$ and $w(2ae_1)=+\infty$. By local uniform convergence off the
poles, positivity near $2ae_1$ and uniform decay at infinity, we can locate
every point attaining $\inf_H w_\varepsilon$ in a fixed compact subset of
$H\cap\{w<0\}$. At each such minimum $x$, we have
$(-\Delta)^{(d-s)/2}w_\varepsilon(x)\ge0$ for small $\varepsilon$.
Reflecting in $\partial H$, we obtain
\begin{align}
 c_{d,s}^{-1}(-\Delta)^{(d-s)/2}w_\varepsilon(x)&= \int_H\big(w_\varepsilon(x)-w_\varepsilon(y)\big)
 \left(\frac{1}{|x-y|^{2d-s}}-\frac{1}{|x-y^*|^{2d-s}}\right)dy\notag\\
 &\quad +2w_\varepsilon(x)\int_H\frac{dy}{|x-y^*|^{2d-s}}<0 .
 \label{eq:reflected-integral}
\end{align}
For $x,y\in H$ we have $|x-y|<|x-y^*|$. Since
$\nabla w_\varepsilon(x)=0$ and $d-s<2$, we may integrate the first term absolutely. We conclude that $w\ge0$. Taking $a=(r+u)/2$,
we obtain $\Psi_V(r)-\Psi_V(u)=w(ue_1)\ge0$ for $0<r<u$.
\end{proof}

\begin{lemma}[Rigidity for indicators]\label{lem:rigidity}
Let $d-2<s<d$. If $\rho_V=\mathbf{1}_F$, then $F=B_R$ up to a null set for some $R>0$.
\end{lemma}

\begin{proof}
By Lemma~\ref{lem:order}, $\Psi_V(0+)=\infty$, $\Psi_V(\infty)=0$ and
\eqref{eq:EL}, we have, for some $0<a\le b\le\infty$,
\[
 \{r>0:\Psi_V(r)=\tau_V\}=[a,b]\cap(0,\infty),\qquad
 \rho_V=1\ \ (r<a),\qquad \rho_V=0\ \ (r>b)\quad\text{a.e.}
\]
Indeed, if $\tau_V=0$, we have $\Psi_V\ge0$ and
$|\{\Psi_V>0\}|\le\int_{{\mathbb{R}}^d}\rho_V\le V$ by \eqref{eq:EL}, hence $b=\infty$.
If $a<b$, we use the fractional Laplacian of $\Psi_V$ on the open annulus to obtain
\[
 \rho_V(r)=C_{d,s}\int_{{\mathbb{R}}^d}
 \frac{\Psi_V(y)-\tau_V}{|re_1-y|^{2d-s}}\,dy,\qquad a<r<b,\qquad C_{d,s}>0 .
\]
On compact subintervals of $(a,b)$, we obtain a continuous representative by
dominated convergence, since $|\Psi_V(y)|\le C(1+|y|^{-s})$ and the integrand
vanishes near $re_1$. For an indicator we therefore have $\rho_V\equiv0$
or $\rho_V\equiv1$ on $(a,b)$. Hence $F=B_a$ or $F=B_b$, with finite
radius since $|F|\le V$. For $a=b$ we obtain $F=B_a$ directly from
\eqref{eq:EL}.
\end{proof}

\begin{lemma}[The boundary force]\label{lem:force}
For $d-2<s<d$, we have strict increase of $-r^{s+1}U_R'(r)$ on $(0,R)$
and strict decrease on $(R,\infty)$. Moreover,
\begin{equation}\label{eq:ball-force-peak}
 \sup_{r>0,\,r\ne R}\frac{-r^{s+1}U_R'(r)}s
 =\lim_{r\to R}\frac{-r^{s+1}U_R'(r)}s=
 \begin{cases}
 \alpha |B_R|/V_*,&d-2<s<d-1,\\
 +\infty,&d-1\le s<d .
 \end{cases}
\end{equation}
\end{lemma}
\begin{proof}
By the divergence theorem, we have
$-U_R'(r)=R^{d-1}\int_{\mathbb S^{d-1}}\theta_1|re_1-R\theta|^{-s}\,d\theta$.
Set $t=r/R$ and $u=\theta_1$. Integrating by parts, we obtain
\[
 \int_{-1}^1\frac{u(1-u^2)^{(d-3)/2}}{(1+t^2-2tu)^{s/2}}\,du
 =\frac{st}{d-1}\int_{-1}^1
       \frac{(1-u^2)^{(d-1)/2}}{(1+t^2-2tu)^{(s+2)/2}}\,du .
\]
Since $|\mathbb S^{d-2}|\int_{-1}^1(1-u^2)^{(d-1)/2}\,du=(d-1)\omega_d$,
\begin{equation}\label{eq:ball-dimension-lift}
 \frac{-(tR)^{s+1}U_R'(tR)}{s|B_R|}=
 \min\{1,t^{s+2}\}
 \mathop{\mkern2mu\rlap{\raise.35ex\hbox{\scriptsize$-$}}\mkern-2mu\int}\nolimits_{\mathbb S^{d+1}}|e_1-\min\{t,1/t\}\eta|^{-s-2}\,d\eta .
\end{equation}
Applying the divergence theorem in dimension $d+2$, we obtain, for $0<v<1$,
\[
 \frac{d}{dv}\mathop{\mkern2mu\rlap{\raise.35ex\hbox{\scriptsize$-$}}\mkern-2mu\int}\nolimits_{\mathbb S^{d+1}}|e_1-v\eta|^{-s-2}\,d\eta
 =\frac{(s+2)(s+2-d)}{|\mathbb S^{d+1}|v^{d+1}}
             \int_{B_v(e_1)}|x|^{-s-4}\,dx>0 .
\]
Thus by \eqref{eq:ball-dimension-lift} we obtain the stated monotonicity.
At $v=1$, we evaluate the beta integral and use Theorem~\ref{th:binding} to obtain
\begin{align*}
 \mathop{\mkern2mu\rlap{\raise.35ex\hbox{\scriptsize$-$}}\mkern-2mu\int}\nolimits_{\mathbb S^{d+1}}|e_1-\eta|^{-s-2}\,d\eta
 &=\frac{|\mathbb S^{d}|\,2^{-(s+2)/2}}{|\mathbb S^{d+1}|}
       \int_{-1}^1(1-u)^{(d-s-3)/2}(1+u)^{(d-1)/2}\,du\\
 &=\begin{cases}
 \dfrac{\Gamma(1+d/2)\Gamma(d-s-1)}
 {\Gamma(d-s/2)\Gamma((d-s)/2)}=\dfrac{\alpha}{V_*},&s<d-1,\\[4pt]
 +\infty,&s\ge d-1 .
 \end{cases}
\end{align*}
As $v\uparrow1$, we pass to the limit by dominated convergence for $s<d-1$,
using $|e_1-v\eta|^2\ge v|e_1-\eta|^2$, and by Fatou's lemma for $s\ge d-1$.
We obtain \eqref{eq:ball-force-peak}. For $s<d-1$ the spherical mean
increases strictly from $1$ to $\alpha/V_*$, so $V_*<\alpha$.
\end{proof}

\begin{proof}[Proof of Theorem~\ref{th:binding} for the Riesz kernel]
For $0<s\le d-2$, we apply Lemma~\ref{lem:long} and \eqref{eq:attainment}.
Let $d-2<s<d$ and $R=R_V$. For $r\ne R$,
\[
 \Psi_R'(r)=sr^{-s-1}\left(-\frac{r^{s+1}U_R'(r)}s-\alpha\right).
\]
If $V\le V_*$, we deduce from Lemma~\ref{lem:force}, continuity at
$R$ and $\Psi_R(\infty)=0$ that
\[
 \Psi_R'(r)<0\quad(r\ne R),\qquad \Psi_R(r)>\Psi_R(R)>\Psi_R(t)>0\quad(0<r<R<t).
\]
By \eqref{eq:calibration} with $p=\mathbf{1}_{B_R}$ and $\tau=\Psi_R(R)$ we obtain
unique attainment by $B_R$. If $V>V_*$, then for small $h>0$,
\[
 \Psi_R(R-h)<\Psi_R(R)<\Psi_R(R+h).
\]
For $\rho_V=\mathbf{1}_{B_R}$, we would obtain $\Psi_R(R-h)\ge\tau_V\ge \Psi_R(R+h)$
by continuity and \eqref{eq:EL}. Hence we exclude $B_R$, and by
Lemma~\ref{lem:rigidity} and \eqref{eq:attainment} we exclude every set
of volume $V$.
\end{proof}

\subsection{The Yukawa kernel}\label{sec:yukawa}

We prove Theorem~\ref{th:binding} for $K(x):=G_\kappa(x)$, $\kappa>0$.
We first compare the potential of a ball with its value on the boundary.

\begin{lemma}\label{y:shell-lemma}
Let $b>0$, $p=\mathbf{1}_{B_b}$ and $\int_{B_b}e^{\kappa y_1}\,dy\le\alpha$.
For $\Psi_p=\alpha G_\kappa-G_\kappa*p$, we have
\[
 \Psi_p(r)\ge \Psi_p(b)\ge \Psi_p(t)\ge0\qquad (0<r<b<t),\qquad
 \Psi_p(b)=\left(\alpha-\int_{B_b}e^{\kappa y_1}\,dy\right)G_\kappa(b).
\]
\end{lemma}

\begin{proof}
Write $M(t)=\mathop{\mkern2mu\rlap{\raise.35ex\hbox{\scriptsize$-$}}\mkern-2mu\int}\nolimits_{\mathbb S^{d-1}} e^{\kappa t\theta_1}\,d\theta$.
For $t<r$, we take the spherical mean $u(t)$ of $G_\kappa(re_1-\cdot)$.
Since $(-\Delta+\kappa^2)e^{\kappa x_1}=0$, we obtain
\[
 (t^{d-1}v')'=\kappa^2t^{d-1}v\quad(v=u,M),\qquad
 u(0)=G_\kappa(r),\quad M(0)=1,\quad u'(0)=M'(0)=0.
\]
By uniqueness of the regular radial solution and symmetry in $r,t$, we obtain
the shell formula of Cunden, Facchi, Ligab\`o and Vivo \cite[Lemma~3]{CFLV},
\[
 \mathop{\mkern2mu\rlap{\raise.35ex\hbox{\scriptsize$-$}}\mkern-2mu\int}\nolimits_{\mathbb S^{d-1}}G_\kappa(re_1-t\theta)\,d\theta
 =M(\min\{r,t\})G_\kappa(\max\{r,t\})\le M(t)G_\kappa(r),\qquad r\ne t .
\]
Here we use $G_\kappa'<0$ and
$M(t)=\mathop{\mkern2mu\rlap{\raise.35ex\hbox{\scriptsize$-$}}\mkern-2mu\int}\nolimits_{\mathbb S^{d-1}}\cosh(\kappa t\theta_1)\,d\theta$,
so $M'(t)>0$ for $t>0$. We have equality for $t<r$.
After integrating in $t$ against $|\partial B_t|\,dt$ over $(0,b)$, we find
\[
 \Psi_p(r)\ge\left(\alpha-\int_{B_b}e^{\kappa y_1}\,dy\right)G_\kappa(r)
 \qquad(r>0),
\]
with equality for $r\ge b$. We conclude by $G_\kappa>0$ and
$G_\kappa'<0$.
\end{proof}

\begin{proof}[Proof of Theorem~\ref{th:binding} for the Yukawa kernel]
By scaling, slicing perpendicular to $e_1$, and integrating the even
powers in the exponential series, we find
\begin{equation}\label{eq:yukawa-ball-transform}
 \begin{aligned}
 \kappa^d\int_{B_b}e^{\kappa y_1}\,dy
 &=\omega_{d-1}\int_{-\kappa b}^{\kappa b} e^u
       \big((\kappa b)^2-u^2\big)^{(d-1)/2}\,du=\Phi_d(\kappa b),\\
 \Phi_d(t)&=\pi^{d/2}\sum_{j=0}^{\infty}
  \frac{t^{d+2j}}{4^j j!\,\Gamma(1+d/2+j)} .
 \end{aligned}
\end{equation}
For $d=3$ we integrate $\pi e^u(t^2-u^2)$ on $(-t,t)$ to obtain
the formula for $\Phi_3(t)$ in Theorem~\ref{th:binding}. For every $d\ge2$
the series is strictly increasing from $0$ to $\infty$ on $(0,\infty)$.
Choose $|B_b|=\min\{V,V_*\}$ with $V_*$ given in
Theorem~\ref{th:binding}. For $p=\mathbf{1}_{B_b}$ and $\tau=\Psi_p(b)$
we obtain from Lemma~\ref{y:shell-lemma} and \eqref{eq:yukawa-ball-transform}
\[
 \tau\ge0,\qquad (V-|B_b|)\tau=0,\qquad
 \Psi_p\ge\tau\ \text{in }B_b,\qquad \Psi_p\le\tau\ \text{on }B_b^c .
\]
By Lemma~\ref{cor:variational-inequalities} we have $\rho_V=p$. Hence
\[
 E(V)\text{ is attained by a set}
 \ \stackrel{\eqref{eq:attainment}}{\Longleftrightarrow}\ |B_b|=V
 \ \Longleftrightarrow\ V\le V_*,
\]
with the unique minimizer $B_{R_V}$ in this range.
\end{proof}

We can also evaluate $V_*$ without inverting $\Phi_d$. With
$[z^n]$ denoting the coefficient of $z^n$ at the origin, we have for
every $\alpha,\kappa>0$
\begin{equation}\label{eq:yukawa-coefficients}
 c_n=[z^n]\frac{1}{1-\Phi_d(z)/(\alpha\kappa^d)},\qquad
 V_*=\frac{\omega_d}{\kappa^d}
       \lim_{n\to\infty}\frac{c_{dn}}{c_{d(n+1)}} .
\end{equation}
Each $c_n$ uses only the terms of degree at most $n$ in
\eqref{eq:yukawa-ball-transform}. To prove convergence, put
$t=\Phi_d^{-1}(\alpha\kappa^d)$ and $g=\gcd(d,2)$.
By positivity of the coefficients of $z^{d+2j}$, the denominator
in \eqref{eq:yukawa-coefficients} has no zero in $|z|<t$. On $|z|=t$,
equality in the triangle inequality requires $(z/t)^d=(z/t)^2=1$.
The poles $t\zeta$, $\zeta^g=1$, are simple since $\Phi_d'(t)>0$.
After subtracting their principal parts, we apply Cauchy's estimate on
a circle of radius $T>t$ enclosing no further pole and obtain
\[
 c_{dn}=\frac{g\,\alpha\kappa^d}{t\Phi_d'(t)}\,t^{-dn}
           +O(T^{-dn}).
\]
Thus the ratios in \eqref{eq:yukawa-coefficients} converge geometrically.
For weak screening, put $u=\kappa^2(\alpha/\omega_d)^{2/d}$.
Expanding \eqref{eq:yukawa-ball-transform} through $j=2$ and substituting
$|B_b|=V_*$ at the screening radius, we obtain
\[
 \frac{V_*}{\alpha}
 =1-\frac{u}{2(d+2)}
   +\frac{(d+8)u^2}{8d(d+2)(d+4)}+O_d(u^3)
 \qquad (u\downarrow0).
\]

\section{Quadratic pair attraction}\label{sec:flock}

We prove Theorem~\ref{thm:flock} by centering at the barycenter and applying
the Riesz boundary force from Lemma~\ref{lem:force}. Without the constraint
$\rho\le1$, Frank, Mateu, Mora, Rondi, Scardia and Verdera
\cite[(1.3)]{FlockFR} recall the isotropic equilibrium density
$C(R^2-|x|^2)_+^{(s+2-d)/2}$ for $d-2<s<d$. For weaker singularities
$\max\{0,d-4\}<s<d-2$, Carrillo and Shu \cite[(5.9)]{CarrilloShu}
studied the corresponding integrable density on $B_R$.

Let $0\le\rho\le1$ have mass $V$ and finite quadratic pair energy. By Fubini's
theorem we may choose $y$ with $\int_{{\mathbb{R}}^d}|x-y|^2\rho(x)\,dx<\infty$, so
$\int_{{\mathbb{R}}^d}|x|^2\rho(x)\,dx<\infty$. Expanding the square, we obtain
\begin{equation}\label{eq:pair-center}
 \frac12\iint_{{\mathbb{R}}^d\times{\mathbb{R}}^d}|x-y|^2\rho(x)\rho(y)\,dx\,dy
 =V\int_{{\mathbb{R}}^d}|x|^2\rho(x)\,dx-
       \left|\int_{{\mathbb{R}}^d}x\rho(x)\,dx\right|^2 .
\end{equation}
We translate the barycenter to the origin and apply the relaxation theorem
of Burchard, Choksi and Topaloglu \cite[Theorem~4.4]{BCT}. For $\beta>0$,
\begin{equation}\label{eq:pair-relax}
 \inf_{|F|=V}\mathcal G_\beta(F)
 =\min_{0\le\rho\le1,\ \int_{{\mathbb{R}}^d}\rho=V}
     \left\{\tfrac\beta2 D(\rho)+V\int_{{\mathbb{R}}^d}|x|^2\rho(x)\,dx\right\}.
\end{equation}

\begin{lemma}[Radial order for the pair energy]\label{lem:pair-order}
In \eqref{eq:pair-relax} we have a unique radial minimizer $\rho$.
For $U(r)=\beta(K*\rho)(r)+Vr^2$ we have
\[
 U(r)\le U(t)\quad(0\le r<t),\qquad
 \rho=\mathbf{1}_F\ \Longrightarrow\ \rho=\mathbf{1}_{B_{R_V}}\quad\text{a.e.}
\]
\end{lemma}
\begin{proof}
From $\int_{|x|>t}\rho\le t^{-2}\int_{{\mathbb{R}}^d}|x|^2\rho$ and lower
semicontinuity we obtain existence. By \eqref{eq:fourier} and rotational
invariance we obtain uniqueness and radial symmetry. By \eqref{eq:split},
$K*\rho\in C_0({\mathbb{R}}^d)$. Taking the first variation at fixed mass, we obtain
some $\lambda\in{\mathbb{R}}$ such that
\begin{equation}\label{eq:pair-EL}
 \rho=1\quad\text{a.e. on }\{U<\lambda\},\qquad
 \rho=0\quad\text{a.e. on }\{U>\lambda\}.
\end{equation}
For $H=\{x_1>a\}$, $a>0$, write $x^*=(2a-x_1,x_2,\ldots,x_d)$ and
$w(x)=U(x)-U(x^*)$. We have
\[
 w(x)-4Va(x_1-a)=\beta\big[(K*\rho)(x)-(K*\rho)(x^*)\big]\to0
 \qquad(|x|\to\infty).
\]
On $H\cap\{w<0\}$ either $U(x)<\lambda$ or $U(x^*)>\lambda$. By
\eqref{eq:pair-EL} and \eqref{eq:fourier}, on this open set we have
\begin{equation}\label{eq:pair-reflected-sign}
 (-\Delta)^{(d-s)/2}\big(w-4Va(\cdot_1-a)\big)
 =\widehat K(e_1)\beta\big(\rho(x)-\rho(x^*)\big)\ge0 .
\end{equation}
Suppose $\inf_Hw<0$. With a smooth nonnegative radial mollifier supported in
$B_\varepsilon$ we preserve the affine term and obtain
$\|w_\varepsilon-w\|_\infty\to0$.
Since $w|_{\partial H}=0$ and $\liminf_{H\ni x\to\infty}w(x)\ge0$,
we may choose a minimum point $x$ of $w_\varepsilon$ in a fixed compact
subset of $H\cap\{w<0\}$ for all small $\varepsilon$.

To apply \eqref{eq:reflected-integral}, we first take the centered
principal value. On each annulus $\delta<|y-x|<L$ the integral of
$(x_1-y_1)|x-y|^{s-2d}$ vanishes. Moving the outer cutoff from
$B_L(x)$ to $B_L(x_0)$, where $x_0$ is the projection of $x$ on
$\partial H$, costs at most
\[
 C_x L^{1+s-2d}|B_L(x)\mathbin\triangle B_L(x_0)|
 \le C_x L^{s-d}\longrightarrow0 .
\]
We may therefore reflect on $B_L(x_0)$ and pass to $L=\infty$.
At the minimum, \eqref{eq:pair-reflected-sign} and
\eqref{eq:reflected-integral} give, for some $c>0$,
\[
 0\le c(-\Delta)^{(d-s)/2}
         \big(w_\varepsilon-4Va(\cdot_1-a)\big)(x)
 \le 2w_\varepsilon(x)\int_H |x-y^*|^{s-2d}\,dy<0 .
\]
Thus $w\ge0$. Taking $a=(r+t)/2$, we obtain $U(t)-U(r)=w(te_1)\ge0$.

Since $U$ is continuous, $U(\infty)=\infty$ and $V>0$, we have
$\{r\ge0:U(r)=\lambda\}=[a,b]$ for some $0\le a\le b<\infty$. By
\eqref{eq:pair-EL},
\[
 \rho=1\ (r<a),\qquad \beta K*\rho=\lambda-Vr^2\ (a<r<b),\qquad
 \rho=0\ (r>b).
\]
At each point of the open annulus we subtract from $\beta K*\rho$ a
smooth compactly supported function equal to $\lambda-V|x|^2$ nearby.
For the difference we may differentiate the fractional Laplacian under
the integral, so $\rho$ has a smooth representative there. If
$\rho=\mathbf{1}_F$, we obtain
$\rho\in\{\mathbf{1}_{B_a},\mathbf{1}_{B_b}\}$ a.e., and hence $\rho=\mathbf{1}_{B_{R_V}}$.
\end{proof}

\begin{proof}[Proof of Theorem~\ref{thm:flock}]
Let $R=R_V$. For any competitor $\rho$ of finite second moment in
\eqref{eq:pair-relax}, set $f=\rho-\mathbf{1}_{B_R}$, so $\int_{{\mathbb{R}}^d}f=0$.
For $\beta=0$, we center at the barycenter and use \eqref{eq:pair-center} to obtain
\[
 V\int_{{\mathbb{R}}^d}|x|^2 f(x)\,dx
 =V\int_{{\mathbb{R}}^d}\big||x|^2-R^2\big|\,|f(x)|\,dx\ge0,
 \qquad\text{with equality precisely for } f=0\ \text{a.e.}
\]
For $\beta>0$, we obtain from \eqref{eq:ball-dimension-lift}
\[
 \frac{-U_R'(tR)}{tR}=s\omega_d R^{d-s-2}
 \min\{1,t^{-s-2}\}\mathop{\mkern2mu\rlap{\raise.35ex\hbox{\scriptsize$-$}}\mkern-2mu\int}\nolimits_{\mathbb S^{d+1}}
 |e_1-\min\{t,1/t\}\eta|^{-s-2}\,d\eta \qquad(t>0,\ t\ne1).
\]
By Lemma~\ref{lem:force} the right side increases strictly on $(0,1)$ and
decreases strictly on $(1,\infty)$. Using its boundary value and $V=\omega_dR^d$,
we obtain
\[
 \sup_{r>0,\ r\ne R}\frac{-U_R'(r)}r
 =\lim_{r\to R}\frac{-U_R'(r)}r
 =\begin{cases}
 \dfrac{s\alpha V}{R^{s+2}V_*}, & d-2<s<d-1,\\[5pt]
 +\infty, & d-1\le s<d .
 \end{cases}
\]
Substituting the Riesz threshold from Theorem~\ref{th:binding}, we find
\[
 \beta\sup_{r>0,\ r\ne R}\frac{-U_R'(r)}r\le 2V
 \quad\Longleftrightarrow\quad V\ge V_*^{\mathrm{pair}} .
\]
For $V\ge V_*^{\mathrm{pair}}$, even at equality, we have
$(\beta U_R(r)+Vr^2)'>0$ for $0<r\ne R$. Thus
\begin{align*}
 &\tfrac\beta2[D(\rho)-D(\mathbf{1}_{B_R})]+V\int_{{\mathbb{R}}^d}|x|^2f(x)\,dx\\
 &\quad=\tfrac\beta2D(f)+\int_{{\mathbb{R}}^d}
 \big|\beta(U_R(|x|)-U_R(R))+V(|x|^2-R^2)\big|\,|f(x)|\,dx
 \ge\tfrac\beta2D(f).
\end{align*}
By \eqref{eq:fourier}, equality of the two energies requires $f=0$.
For $V<V_*^{\mathrm{pair}}$, we have $(\beta U_R(r)+Vr^2)'<0$ on $0<|r-R|<\varepsilon$
for some $\varepsilon>0$. By \eqref{eq:pair-EL} we exclude $B_R$, and by
Lemma~\ref{lem:pair-order} we exclude every other centered set of volume $V$.
We conclude by translating back in \eqref{eq:pair-center}.
\end{proof}

\bigskip
\noindent\textbf{Acknowledgements.}
We used OpenAI's ChatGPT to help develop and check parts of the mathematical
arguments.

\end{document}